\documentclass[11pt,letterpaper,oneside]{amsart}
\usepackage[T1]{fontenc}
\usepackage[utf8]{inputenc}
\usepackage[letterpaper,hmarginratio=2:3,textwidth=6.10in,textheight=8.74in,top=1.04in,
 headheight=14pt,headsep=17pt,footskip=29pt]{geometry}
\usepackage{amsmath,amsthm,mathtools}
\usepackage{microtype,xcolor}
\definecolor{ink}{RGB}{22,43,65}
\usepackage[unicode,colorlinks=true,linkcolor=ink,citecolor=ink,urlcolor=ink,
 pdftitle={Gradient estimates for fully nonlinear equations on K\"ahler manifolds},
 pdfauthor={Bin Guo and Jian Song},
 pdfsubject={Complex Hessian equations and quantitative gradient estimates}]{hyperref}

\AtBeginDocument{\setlength{\abovedisplayskip}{7pt plus 2pt minus 2pt}
\setlength{\belowdisplayskip}{7pt plus 2pt minus 2pt}
\setlength{\abovedisplayshortskip}{3pt plus 2pt}
\setlength{\belowdisplayshortskip}{6pt plus 2pt minus 1pt}}
\numberwithin{equation}{section}
\newtheorem{thm}{Theorem}
\newtheorem{lem}{Lemma}[section]
\newtheorem{prop}[lem]{Proposition}
\newtheorem{cor}{Corollary}
\theoremstyle{remark}
\newtheorem{rem}[lem]{Remark}
\newtheorem{ex}[lem]{Example}
\newcommand{\ddbar}{i\partial\bar\partial}
\newcommand{\T}{\operatorname{tr} B}
\newcommand{\Rk}{\mathcal R}
\newcommand{\eps}{\varepsilon}
\newcommand{\R}{\mathbb R}
\newcommand{\C}{\mathbb C}
\newcommand{\tr}{\operatorname{tr}}
\newcommand{\diag}{\operatorname{diag}}
\newcommand{\dmu}{d\mu}
\newcommand{\av}{S_{t,N}}
\newcommand{\para}[1]{\par\smallskip\noindent\textit{#1.}\enspace}
\newcommand{\arxiv}[1]{\href{https://arxiv.org/abs/#1}{arXiv:#1}}
\newcommand{\doi}[2]{\href{https://doi.org/#1}{#2}}

\title[Gradient estimates for fully nonlinear equations]
{Gradient estimates for fully nonlinear equations
on K\"ahler manifolds}\thanks{Work supported in part by the National Science Foundation under grants DMS-2203607, DMS-2303508,
DMS-2505575 and the Simons Foundation under grant MPS-TSM-00946730.}

\author{Bin Guo}
\address[Bin Guo]{Department of Mathematics and Computer Science,\newline
\hspace*{\parindent}Rutgers University, Newark, NJ 07102, USA}
\email{\href{mailto:bguo@rutgers.edu}{bguo@rutgers.edu}}

\author{Jian Song}
\address[Jian Song]{Department of Mathematics,\newline
\hspace*{\parindent}Rutgers University, Piscataway, NJ 08854, USA}
\email{\href{mailto:jiansong@math.rutgers.edu}{jiansong@math.rutgers.edu}}

\date{}

\begin{document}

\begin{abstract}
We obtain gradient estimates for complex Hessian equations on compact
K\"ahler manifolds. For the $k$-Hessian equation with density $h^k$,
we give explicit bounds in terms of the $L^p$ norm of $\nabla h$
for $p>n$, where $n$ is the complex dimension. We also obtain estimates
in terms of the $L^s$ norm of $\nabla\log(h^k)$ with respect to the
Hessian measure for $s>2n-k$. For a class of concave fully nonlinear
equations, the dependence on the derivative is expressed in terms
of the growth of the operator as one eigenvalue tends to infinity.
The proof uses a regularization by the heat equation and auxiliary
complex Monge-Amp\`ere equations.
\end{abstract}

\maketitle

\section{Introduction}

The purpose of this paper is to study the dependence of the gradient
of a solution of a complex Hessian equation on the first derivatives
of the right hand side. There are two questions. In which $L^p$
spaces can one measure these derivatives? Given such a $p$, how does
the gradient bound grow with the $L^p$ norm?

\smallskip
The first question arises already for the complex Monge-Amp\`ere
equation. Throughout this paper $(X,\omega)$ is a compact connected
K\"ahler manifold of complex dimension $n$. For a real function
$h$ we write $\nabla h$ for its complex gradient, with the convention
$|\nabla h|^2=\sum_i|h_i|^2$ in a unitary frame of the fixed metric $\omega$.
Consider the equation
\begin{equation}\label{introMA}
 (\omega+\ddbar u)^n=f\omega^n,\qquad \omega_u=\omega+\ddbar u>0 .
\end{equation}
We take the length of $\nabla\log f$ with respect to $\omega$ and integrate
with respect to the volume form of $\omega_u$. Guo, Phong
and Sturm \cite[Corollary 3]{GPS} showed that a bound for
\begin{equation}\label{introI}
 \int_X|\nabla\log f|^p f\,\omega^n
\end{equation}
gives a gradient estimate for $u$ if $p>n$, $f$ is bounded in
$L^{1+\eps}$ and one of several conditions on $f^{-1}$ holds.
The last condition was subsequently removed by Guo, Phong, Song
and Sturm \cite{GPSS}.

\smallskip
At $p=n$ the integral in \eqref{introI} has another
interpretation. Writing $f=h^n$, we have
\begin{equation}\label{identity}
 |\nabla\log f|^n f=n^n|\nabla h|^n.
\end{equation}
For the complex $k$-Hessian equation, $2\le k<n$, these two ways of
measuring the derivative lead to different critical exponents.
We give estimates for both norms and keep track of the dependence
on the derivative in each case.

\smallskip
For the second question it is instructive to start with
$\Delta_\omega u=h-c$, where $c$ is constant. If the oscillation
of $u$ is bounded, the heat equation gives
\begin{equation*}
 \|\nabla u\|_{L^\infty}\le C(1+\|\nabla h\|_{L^\infty})^{1/3}.
\end{equation*}
For the $k$-Hessian equation with density $h^k$ we obtain the
power $k/(k+2)$. We shall see how this power arises from the
first variation of the equation and how it changes when
$\nabla h$ is bounded only in $L^p$.

\smallskip
We now give the precise statements. Unless otherwise indicated, we take
all norms with respect to $d\mu=\omega^n/\int_X\omega^n$. Let $\chi$
be a smooth real $(1,1)$-form on $X$. We do not require $\chi$ to
be closed. Put $\chi_u=\chi+\ddbar u$ and consider the equation
\begin{equation}\label{hessian}
 \chi_u^k\wedge\omega^{n-k}=h^k\omega^n,\qquad \sup_Xu=0 .
\end{equation}
Here $h$ is smooth and strictly positive. A form is $k$-positive if
its eigenvalues with respect to $\omega$ belong to the cone
\begin{equation*}
 \Gamma_k=\{\lambda\in\R^n:\sigma_j(\lambda)>0,\ 1\le j\le k\},
\end{equation*}
where $\sigma_j$ is the $j$-th elementary symmetric function. We assume
that $\chi$ and $\chi_u$ are $k$-positive. For $k<n$, $\chi$ may
have negative eigenvalues. We fix $q>n$ and a constant $K_0$ such that
\begin{equation}\label{entropy}
 \int_X h^n\log^q(e+h)\,\dmu\le K_0 .
\end{equation}
For instance, \eqref{entropy} follows from a bound for
$\|h\|_{L^{n+\eps}}$ for any $\eps>0$. In particular, we prescribe
neither a pointwise upper bound for $h$ nor a positive lower bound. Our first theorem gives an explicit bound for \(\|\nabla u\|_{L^\infty}\) in terms of the gradient of the right-hand side \(h\). Unless otherwise specified, all gradients are taken with respect to the fixed K\"ahler metric \(\omega\).

\begin{thm}\label{thk}
Let $2\le k\le n$ and let $u$ be a smooth solution of
\eqref{hessian} under the above assumptions. For $n<p<\infty$, put
$D_p=1+\|\nabla h\|_{L^p}$. Then
\begin{equation}\label{kfinite}
 \|\nabla u\|_{L^\infty}
 \le C_p\big\{D_p\log^{n/p}(e+D_p)\big\}^{k/(k+2-2n/p)} .
\end{equation}
For $p=\infty$ we have
\begin{equation}\label{ksup}
 \|\nabla u\|_{L^\infty}
 \le C\big(1+\|\nabla h\|_{L^\infty}\big)^{k/(k+2)} .
\end{equation}
The constant $C$ depends only on $X,\omega,\chi,k,q,K_0$. The
constant $C_p$ depends in addition on $p$.
\end{thm}

Next we use the Hessian measure. Thus $f=h^k$, and we set
\begin{equation}\label{weightnorm}
 W_s=1+\bigg(\int_X|\nabla\log f|^s f\,\dmu\bigg)^{1/s}.
\end{equation}

\begin{thm}\label{weightmeasure}
Under the hypotheses of Theorem~\ref{thk}, for any $2n-k<s<\infty$,
\begin{equation}\label{weighted}
 \|\nabla u\|_{L^\infty}
 \le C_s W_s^{\,s/(s+2k-2n)}\log(e+W_s).
\end{equation}
The logarithm can be omitted if $q(1-(2n-k)/s)>n$. In particular,
it can be omitted for each fixed $s>2n-k$ if $h$ is bounded in
$L^{n+\eps}$, with the constant then depending also on $\eps$ and
this bound. For $s=\infty$ we have
$\|\nabla u\|_{L^\infty}\le C(1+\|\nabla\log f\|_{L^\infty})$ under
\eqref{entropy} alone.
\end{thm}

\begin{cor}\label{MAcor}
Let $u$ be a smooth solution of \eqref{introMA} with $f>0$. For
$n<s<\infty$ and $\eps>0$ we have
\begin{equation}\label{MAlinear}
 \|\nabla u\|_{L^\infty}\le C\bigg\{1+
 \bigg(\int_X|\nabla\log f|^s f\,\dmu\bigg)^{1/s}\bigg\}.
\end{equation}
Here $C$ depends only on $X,\omega,s,\eps$ and an upper bound for
$\|f\|_{L^{1+\eps}}$. In particular there is no condition on $f^{-1}$.
\end{cor}

At $p=n$ and $s=2n-k$ we obtain gradient estimates under additional
logarithmic integrability assumptions. We refer to
Section~\ref{sec:critical} for the precise statements. It remains
open whether the powers in \eqref{kfinite} and \eqref{ksup} are
optimal and whether the logarithm in \eqref{kfinite} is necessary.

\smallskip
We recall some of the earlier results. In Yau's proof of the
Calabi conjecture \cite{Y}, the estimate for the Laplacian gives
a gradient bound once the $C^0$ estimate is known. It involves
second derivatives of $\log f$. For direct estimates of the gradient
in terms of first derivatives, see Hanani \cite{Ha}, B{\l}ocki
\cite{B} and Phong and Sturm \cite{PS}. In B{\l}ocki's estimate
the derivative occurs in the form $\nabla(f^{1/n})$.

\smallskip
Guo, Phong and Tong \cite{GPTg} used the Alexandrov-Bakelman-Pucci
maximum principle to replace pointwise control of this derivative by
an $L^{2n}$ bound, assuming also an upper bound for $f$. To compare
the measures in these estimates, observe that for $f=h^k$,
\begin{equation}\label{twoforms}
 k^p\int_X|\nabla h|^p\,\dmu
 =\int_X|\nabla\log f|^p f^{p/k}\,\dmu .
\end{equation}
For $k=n$ and $p=2n$ the weight on the right is $f^2$.
The Green function argument of \cite{GPS} gives the weight $f$.
For this weight Liu \cite[Theorem 3.1]{Liu} obtained a gradient
estimate assuming $f\in L^{1+\eps}$ and
integrability of $|\nabla\log f|^n\log^b(1+|\nabla\log f|)$
in $f\,d\mu$ for some $b>n$. We compare this condition with
Theorem~\ref{critical} in Section~\ref{sec:critical}.

\smallskip
For $n>1$, the linear dependence in Corollary~\ref{MAcor} is
already implicit in \cite{GPS,GPSS}.
Indeed, in (4.14) of \cite{GPS} take the fixed background and
the trivial divisor, and denote by $M$ the maximum of the
truncated weighted gradient square there. Since $s/(s-1)<n/(n-1)$,
the Green function has a uniform $L^{s/(s-1)}$ bound in the new
volume form. Keeping the derivative norm in H\"older's inequality
and using Lemma 12 of \cite{GPS} for the other terms gives, for
some fixed $\eta>0$,
\begin{equation*}
 M\le C+C M^{1-\eta}+C\sqrt M\,W_s .
\end{equation*}
Thus $\sqrt M\le C W_s$. The weight is bounded above and below
by positive constants. Here we used the improvement of the Green
function estimate following Proposition 1.1 of \cite{GPSS}, which
removes the assumption on $f^{-1}$. See also \cite[Remark 3.2]{Liu}.

\smallskip
For $1<k<n$, the second order estimate of Hou, Ma and Wu \cite{HMW}
depends quadratically on the gradient. Dinew and Ko{\l}odziej
\cite{DK} obtained the gradient bound by a blow-up argument and
a Liouville theorem. For the extension to Hermitian manifolds and
more general equations under a subsolution condition, see
Sz\'ekelyhidi \cite{Sz}. Earlier, Hou \cite{Ho} gave a direct
gradient estimate under nonnegative holomorphic bisectional
curvature.

\smallskip
Recent proofs by Chu and Liu \cite{CL}, Zhang and Zhang \cite{ZZ}
and Huang, Zhang and Zhang \cite{HZZ} use a modulus of continuity
or interpolation together with second order estimates. In particular
the explicit bound in \cite[Theorem 1.2]{CL} involves second
derivatives of $h$. Jin, Liu and Zhang \cite[Theorem 1.1]{JLZH}
proved a global $C^{2,\alpha}$ estimate on compact Hermitian
manifolds assuming a $C^\alpha$ bound for the logarithmic density.
For $k=2$ and $\chi$ closed, their modulus of continuity in the
K\"ahler case \cite[Theorem 1.3]{JLZ} yields a sharper gradient
bound when the density has a fixed upper bound and $p>2n$.

\smallskip
In \cite[Theorem 1.1]{GS} we gave a direct proof of the
gradient estimate for a class of concave equations on Hermitian
manifolds. Under a strict sup-slope condition the estimate depends
on upper bounds for $h$ and $|\nabla h|$ and is independent of
$\inf_X h$. The proof compares $u$ with a nearby smooth admissible
function $v$. In (3.15) of \cite{GS} the bound for $|\nabla h|$
enters the choice of the weight and hence the required closeness
of $v$ to $u$. To estimate the dependence on $\nabla h$, we
choose both the weight and the comparison function using only
the fixed data and \eqref{entropy}. The derivative of $h$ then
enters a pointwise differential inequality which we can use even
where $|\nabla h|$ is large.

\smallskip
We turn now to fully nonlinear equations. Let $\Gamma$ be an open
convex symmetric cone, $\Gamma_n\subseteq\Gamma\subseteq\Gamma_1$.
We use the same letter for the cone of Hermitian matrices with
eigenvalues in $\Gamma$. Write
$A_u=\omega^{-1}(\chi+\ddbar u)$. We consider the equation
\begin{equation}\label{PDE}
 F(A_u)=h,\qquad A_u\in\Gamma,\qquad \sup_Xu=0 .
\end{equation}
The function $F$ is a smooth positive symmetric function of the
eigenvalues, homogeneous of degree one. Denote its derivative by the
Hermitian matrix $B(A)$, so that $DF(A)[Q]=\tr(B(A)Q)$. We assume
ellipticity, $B(A)>0$, and the structural condition
\begin{equation}\label{det}
 \det B(A)\ge\gamma>0\quad\hbox{for all }A\in\Gamma .
\end{equation}
We require $A_0=\omega^{-1}\chi\in\Gamma$ everywhere. Equivalently,
one may start with a fixed smooth $\underline u$ with
$A_{\underline u}\in\Gamma$, replace $\chi$ by $\chi_{\underline u}$
and subtract $\underline u$ from $u$, adjusting the normalization.
The estimates then depend also on $\underline u$.

\smallskip
Condition \eqref{det} was introduced in \cite{GPT} for $L^\infty$
estimates by comparison with an auxiliary Monge-Amp\`ere equation.
Guo and Phong \cite{GP} extended the argument to Hermitian
manifolds by solving the auxiliary equation in a coordinate ball.
For the Monge-Amp\`ere and Hessian equations, Ko{\l}odziej \cite{K}
and Dinew and Ko{\l}odziej \cite{DK0} had previously obtained
the corresponding estimates by pluripotential theory under
integrability assumptions on the density. On the positive cone
$\Gamma_n$, Chen, Ma and Sheng \cite[Theorem 1]{CMS} obtained
gradient estimates for K\"ahler potentials under \eqref{det} with
pointwise bounds on the data.

\smallskip
In what follows we assume that $F$ is concave. The dependence of
our estimate on $\nabla h$ can be expressed in terms of the values
of $F$ on a simple family of matrices. For an orthogonal projection
$E$ onto a complex line, put
\begin{equation}\label{Rdef}
 \Rk(t)=F(I+tE)=F\big(\diag(1+t,1,\ldots,1)\big),\qquad t\ge0 .
\end{equation}

\begin{thm}\label{general}
Let $F$ be concave and satisfy the above assumptions. Let $u$ be a
smooth solution of \eqref{PDE} with \eqref{entropy}. Put
$Y=(1+\|\nabla u\|_{L^\infty}^2)^{1/2}$. Then, for $n<p\le\infty$,
\begin{equation}\label{profileestimate}
 Y\Rk(Y^2)^{1-n/p}\le C_pD_p\log^{n/p}(e+D_p).
\end{equation}
Here $D_p=1+\|\nabla h\|_{L^p}$, with $n/p=0$ for $p=\infty$. The
constant depends only on $X,\omega,\chi,\Gamma,F,\gamma,q,K_0$ and $p$.
\end{thm}

For the normalized $k$-Hessian operator the function in \eqref{Rdef}
is $(1+kt/n)^{1/k}$. This gives precisely Theorem~\ref{thk}.

\smallskip
We describe the proof. The following regularization of admissible
potentials may be of independent interest. Write the heat operator
$P_t=\exp(t\Delta_\omega)$, where $\Delta_\omega u=\tr_\omega\ddbar u$.
Although $A_{P_tu}$ need not stay in $\Gamma$, the average
\begin{equation}\label{defS}
 \av u=\frac1N\int_{te^{-N}}^t P_su\,\frac{ds}{s}
\end{equation}
satisfies $A_{\av u}+(C/N)I\in\Gamma$ for $0<t\le1$ and $N\ge1$.
Moreover, if $h=F(A_u)$, then
\begin{equation}\label{introheat}
 F\big(A_{\av u}+(C/N)I\big)\ge \av h .
\end{equation}
Thus the same heat average occurs on both sides of the equation.
The constant depends only on $X,\omega,\chi,\Gamma$ and a bound
for the oscillation of $u$. In particular, Proposition~\ref{heat}
requires neither \eqref{det} nor \eqref{entropy}.

\smallskip
We explain the choice of the average in \eqref{defS}. On a K\"ahler
manifold the complex Hessian of $P_su$ satisfies a heat equation
with a curvature term linear in the Hessian. We show that the error
it produces can be compensated for by adding
$Cs(\partial_sP_su+K)I$ to $A_{P_su}$, where $K$ is fixed.
Averaging with respect to $ds/s$ now gives a difference of values
of $P_su$ at the two endpoints. Thus the loss of admissibility is
controlled by the oscillation of $u$, independently of its derivatives.

\smallskip
A slight rescaling of \eqref{defS} gives an admissible function $v$.
By comparing $u$ and $v$ with the aid of a single auxiliary
Monge-Amp\`ere equation on $X$, we can make $\|v-u\|_{L^\infty}$ as
small as we wish, uniformly for all solutions satisfying
\eqref{entropy}. Once the required accuracy is fixed, all derivatives
of $v$ are bounded independently of the derivatives of $h$.

\smallskip
The next step is to use the exponent in the test function of
\cite[(3.11)]{GS} as a variation of $u$. Its complex Hessian contains
a positive multiple of the matrix formed from $\nabla(v-u)$ and
its conjugate. This matrix has rank at most one, so its $k$-Hessian
vanishes for $k>1$. If we add to it the identity, available from
the strict admissibility of $\chi$, its contribution to the first
variation is at least $\Rk(|\nabla(v-u)|^2)$. This observation
accounts for the occurrence of $\Rk$ in the theorem.

\smallskip
Finally, if $M$ is the maximum of the weighted square of the
gradient, the adverse terms in the differential inequality near this
maximum have sizes $Mh$ and $\sqrt M|\nabla h|$. The favorable
term has size $M\Rk(M)$. Thus only the parts of $h$ and $|\nabla h|$
above small multiples of $\Rk(M)$ and $\sqrt M\Rk(M)$, respectively,
can cause a difficulty. We construct an auxiliary potential
for each of these two parts. The first is controlled by \eqref{entropy}.
The $L^n$ norm of the second part is bounded by
\begin{equation*}
 C_pD_p^{p/n}\big(\sqrt M\,\Rk(M)\big)^{1-p/n},\qquad n<p<\infty .
\end{equation*}
This is where the difference between $p$ and $n$ enters the estimate.

\smallskip
Sections~\ref{sec:variation} and \ref{sec:heat} give the comparison
and regularization arguments. The differential inequality and the
proofs of Theorems~\ref{thk}, \ref{weightmeasure} and \ref{general}
are given in Sections~\ref{sec:grad} and \ref{sec:tails}.
Section~\ref{sec:critical} treats the critical exponents. We conclude
with a brief \hyperref[hermitian]{remark on the Hermitian case}.

\medskip

\noindent{\bf Disclosure of AI assistance}: 
Since our paper \cite{GS} appeared, we have sought a canonical way
to construct smooth admissible functions uniformly close to a given
solution. We asked ChatGPT (Astra~6.3) to explore this question
using the heat flow. It developed the construction presented in
Proposition~\ref{comparison}. ChatGPT also provided substantive
assistance in writing this paper. We have verified the mathematical
arguments and results and take full responsibility for the contents
of the paper.

\section{The first variation and the auxiliary equation}\label{sec:variation}

We identify real $(1,1)$-forms with Hermitian matrices in unitary
frames. Write $\mathcal{D}v=\omega^{-1}\ddbar v$, so $A_v=A_0+\mathcal{D}v$ and
$\Delta_\omega v=\tr \mathcal{D}v$.

At a solution of \eqref{PDE} let
$B=B(A_u)$. The linearization is
\begin{equation*}
 Lz=\tr(B\mathcal{D}z).
\end{equation*}
We write $|\zeta|_B^2=\zeta^*B\zeta$ for a column $\zeta$.
We will repeatedly use Euler's identity $\tr(BA_u)=h$, or equivalently
\begin{equation}\label{Euler}
 Lu=h-\tr(BA_0).
\end{equation}
By strict admissibility and compactness
we can choose $0<\delta\le1$ such that
\begin{equation}\label{margin}
 A_0-2\delta I\in\Gamma\qquad\text{on }X .
\end{equation}
Throughout the paper $c,C$ denote positive constants which may
change from line to line. Unless indicated otherwise, their
dependence is as in Theorem~\ref{general}, except that the constants
in Sections~\ref{sec:variation} to \ref{sec:grad} are independent
of $p$ and of the derivatives of $h$.

\begin{lem}\label{supportlemma}
If $F$ is concave, then for $A,Q\in\Gamma$,
\begin{equation}\label{support}
 \tr\big(B(A)(Q-A)\big)
 \ge F(Q)-F(A)\ge F(A)\log\frac{F(Q)}{F(A)} .
\end{equation}
In particular
\begin{equation}\label{inf}
 F(Q)=\inf_{A\in\Gamma}\tr\big(B(A)Q\big).
\end{equation}
For every $\zeta\in\C^n$ we have
\begin{equation}\label{rank}
 \T+|\zeta|_B^2\ge \Rk(|\zeta|^2).
\end{equation}
\end{lem}

\begin{proof}
First, convexity of $\Gamma$ and concavity of $F$ pass from
eigenvalues to Hermitian matrices. Indeed, the
diagonal of a Hermitian matrix in any unitary frame is a doubly
stochastic average of its eigenvalues, and thus a convex combination
of their permutations. Apply this observation to $A$ and $Q$ in a
frame diagonalizing $(1-s)A+sQ$, and use symmetry and concavity on
the eigenvalue cone.

\smallskip
The derivative at zero of $s\mapsto F((1-s)A+sQ)$ bounds its
increment on $[0,1]$ from above. The second inequality in
\eqref{support} follows from $a-1\ge\log a$ for $a>0$. By Euler's
identity, $\tr(B(A)A)=F(A)$, so $\tr(B(A)Q)\ge F(Q)$ with equality
at $A=Q$. The eigenvalues of $I+\zeta\zeta^*$ are $1+|\zeta|^2,1,\ldots,1$,
which gives \eqref{rank}.
\end{proof}

We have included the proof to point out the equality in \eqref{inf}.
It describes just how much can be obtained from the pairing with a
positive matrix without further information on $A_u$. For a more
general discussion of duality for G{\aa}rding operators see \cite{HL}.

\smallskip
For example, the first inequality of \eqref{support} applied at
$A_u$ to $A_v$ reads
\begin{equation*}
 L(v-u)\ge F(A_v)-h
\end{equation*}
as in \cite[(3.2)]{GS}. For the normalized operator
\begin{equation*}
 F_k(A)=\bigg(\frac{\sigma_k(A)}{\binom nk}\bigg)^{1/k}
\end{equation*}
and a solution $F_k(A_u)=h$, write $\rho=F_k(A_v)^k/h^k$ for any
admissible $v$. Then
\eqref{support} gives
\begin{equation}\label{logvariation}
 \frac{k}{h}L(v-u)\ge k(\rho^{1/k}-1)\ge\log\rho .
\end{equation}
Writing $\chi_u=\chi+\ddbar u$, the operator on the left is the
linearization of the logarithm of the Hessian density,
\begin{equation*}
 \frac{k}{h}Lz
 =k\,\frac{\ddbar z\wedge\chi_u^{k-1}\wedge\omega^{n-k}}
               {\chi_u^k\wedge\omega^{n-k}} .
\end{equation*}
For $k=n$, the inequality is just
\begin{equation*}
 \Delta_{\chi_u}(v-u)\ge n(\rho^{1/n}-1)\ge\log\rho .
\end{equation*}
For the gradient estimate we retain the first difference in
\eqref{support}.

\smallskip
We record two consequences of \eqref{det}.
For $Q>0$ the arithmetic-geometric mean applied to
$B(A)^{1/2}QB(A)^{1/2}$ gives
\begin{equation}\label{ag}
 \tr(B(A)Q)\ge c_0(\det Q)^{1/n},\qquad c_0=n\gamma^{1/n}.
\end{equation}
Since $A+sQ\in\Gamma$ for $s\ge0$, integration gives the inequality
of Mc Gowan \cite[Lemma 2.1]{McG},
\begin{equation}\label{inc}
 F(A+Q)-F(A)=\int_0^1\tr\big(B(A+sQ)Q\big)\,ds
 \ge c_0(\det Q)^{1/n}.
\end{equation}
A condition of this type, with a general power of $\det Q$, is used
in \cite[Definition 2.4]{FMW}. It also follows that the strict
sup-slope condition in \cite[(1.3)]{GS} is automatic in our
setting. Indeed by \eqref{margin} and \eqref{inc}, for any rank-one
orthogonal projection $E$,
\begin{equation*}
 F(A_0+tE)\ge F(A_0-\delta I)+c_0\delta(1+t/\delta)^{1/n}.
\end{equation*}
Thus $F(A_0+tE)$ tends to infinity uniformly in $x$ and $E$.

\smallskip
Combining \eqref{inf} and \eqref{ag} gives
\begin{equation}\label{Rbounds}
 c_0(1+s)^{1/n}\le\Rk(s)\le C(1+s).
\end{equation}
The upper bound follows by testing \eqref{inf} at $A=I$.
The function $\Rk$ is nondecreasing and concave. In particular,
$\Rk(\theta s)\ge\theta\Rk(s)$ for $0<\theta<1$.

\begin{proof}[Deduction of Theorem~\ref{thk} from Theorem~\ref{general}]
The concavity of $F_k$ on $\Gamma_k$ follows from G{\aa}rding's
inequality \cite{G}. Take $B=DF_k(A)$. Applying \eqref{inf} to
$Q=B^{-1}$ and using Maclaurin's inequality gives
\begin{equation*}
 n\ge F_k(B^{-1})\ge(\det B)^{-1/n}.
\end{equation*}
Thus \eqref{det} holds with $\gamma=n^{-n}$. The eigenvalues of
$I+sE$ are $1+s,1,\ldots,1$. There are $\binom{n-1}{k-1}$ products containing $1+s$ in the
expansion of $\sigma_k$. Thus
\begin{equation}\label{Rk}
 \Rk(s)=(1+ks/n)^{1/k}.
\end{equation}
Substitution in \eqref{profileestimate} gives both estimates.
\end{proof}

\begin{ex}\label{mixed}
Let $a_j\ge0$, $\sum_{j=1}^m a_j=1$, and consider the operator
\begin{equation*}
 F=\prod_{j=1}^m F_j^{a_j}\quad\text{on }\Gamma_m .
\end{equation*}
The weighted geometric mean is concave and increasing in each
argument of positive weight. Thus $F$ is concave. On positive
matrices $F(Q)\ge(\det Q)^{1/n}$, so the preceding argument gives
\eqref{det}. Here
\begin{equation*}
 \Rk(s)=\prod_{j=1}^m\big(1+(j/n)s\big)^{a_j/j}.
\end{equation*}
Consequently the power of $D_\infty$ is $1/(1+2\alpha)$ with
$\alpha=\sum_{j=1}^m a_j/j$.
\end{ex}

\para{The auxiliary potential}
Given $b\ge0$, we seek a function $P\le0$ with $LP\ge b-\alpha\T$.
We will need to control both $\alpha$ and $\|P\|_{L^\infty}$. By
\eqref{ag} it suffices to prescribe a lower bound for the
Monge-Amp\`ere measure of $\alpha\omega+\ddbar P$. We first record
the dependence of the oscillation of a K\"ahler potential on a
higher norm of its volume form.

\smallskip
Let $R>0$ be smooth with $\int_X R\,\dmu=1$. By Yau's theorem
\cite{Y} there is a unique smooth $\psi$ with $\sup_X\psi=0$ and
\begin{equation}\label{ma}
 (\omega+\ddbar\psi)^n=R\omega^n,\qquad \omega+\ddbar\psi>0.
\end{equation}
By \cite[Theorem 1]{GPT}, a bound for
$\int_X R\log^\ell(e+R)\,\dmu$ for some $\ell>n$ gives a bound
for $\|\psi\|_{L^\infty}$. For $1<r\le\infty$ we have
\begin{equation}\label{oscR}
 \|\psi\|_{L^\infty}\le C_r\log(e+\|R\|_{L^r}).
\end{equation}
For completeness we give the short argument for this dependence
on $\|R\|_{L^r}$.

\smallskip
Uniform exponential integrability for normalized K\"ahler potentials
gives $\mu\{\psi<-t\}\le Ce^{-ct}$, see e.g. \cite[Theorem 1.1]{Li}.
Fix $1<r'<r$. Then
\begin{equation*}
 \|{\bf1}_{\{\psi<-t\}}R\|_{L^{r'}}
 \le\|R\|_{L^r}\,\mu\{\psi<-t\}^{1/r'-1/r}.
\end{equation*}
Take $t=C_r\log(e+\|R\|_{L^r})$ so that the right hand side is at most
$1/3$. Let $0\le\rho\le1$ be a smooth cutoff, zero on $\{\psi\ge-t\}$
and one on $\{\psi\le-t-1\}$. Solve \eqref{ma} for $\tilde\psi$ with
density
\begin{equation*}
 \tilde R=\frac{1+3\rho R}{1+3\int_X \rho R\,\dmu}.
\end{equation*}
Then $\|\tilde R\|_{L^{r'}}\le2$ and $\tilde R>R$ on $\{\psi\le-t-1\}$.
At a maximum of $\tilde\psi-\psi$ the complex Hessians are ordered
and hence $\tilde R\le R$. It follows that
$\max_X(\tilde\psi-\psi)\le t+1$. Since $\|\tilde\psi\|_{L^\infty}\le C$
by the estimate just recalled, this proves \eqref{oscR}.

\begin{lem}\label{aux}
Let $b\ge0$ be smooth and $\|b\|_{L^n}\le m$ with $m>0$. There exist a
positive number $\alpha$ and a smooth $P\le0$ such that
$Q=\alpha I+\mathcal{D}P$ is positive definite and
\begin{equation}\label{auxdet}
 c_0(\det Q)^{1/n}>b .
\end{equation}
In particular,
\begin{equation}\label{bar}
 LP\ge b-\alpha\T.
\end{equation}
For $n<p\le\infty$ we can take
\begin{equation}\label{logcost}
 \alpha+\|P\|_{L^\infty}\le C_p m\log(e+\|b\|_{L^p}/m).
\end{equation}
If $\int_X(b/m)^n\log^\ell(e+b/m)\,\dmu\le1$ for some $\ell>n$,
we can take $\alpha+\|P\|_{L^\infty}\le C_\ell m$.
\end{lem}

\begin{proof}
Let $\psi$ solve \eqref{ma} with
\begin{equation}\label{auxdensity}
 R=\frac{m^n+b^n}{m^n+\int_X b^n\,\dmu}.
\end{equation}
Set $\alpha=2^{1/n}m/c_0$ and $P=\alpha\psi$. Then
$Q=\alpha(I+\mathcal{D}\psi)>0$. Since the denominator in \eqref{auxdensity}
is at most $2m^n$, we have
\begin{equation*}
 c_0(\det Q)^{1/n}=2^{1/n}mR^{1/n}
 \ge(m^n+b^n)^{1/n}>b.
\end{equation*}
This proves \eqref{auxdet}, and \eqref{bar} follows from \eqref{ag}.
Since $\|R\|_{L^{p/n}}\le1+(\|b\|_{L^p}/m)^n$, \eqref{oscR} gives
\eqref{logcost}. Under the last hypothesis of the lemma we have
$\int_X R\log^\ell(e+R)\,\dmu\le C_\ell$, so the last assertion
follows from \cite[Theorem 1]{GPT}.
\end{proof}

\begin{cor}\label{small}
Assume \eqref{entropy}. Given any $\eps>0$, there exists
$\sigma>0$ depending only on $\eps$ and the fixed data such that if
$0\le b\le h$ is smooth and $\mu\{b>0\}\le\sigma$, the function
and constant in Lemma~\ref{aux} can be chosen with
\begin{equation}\label{smalldata}
 \alpha+\|P\|_{L^\infty}\le\eps.
\end{equation}
\end{cor}

\begin{proof}
Fix $n<\ell<q$, and take $m>0$ sufficiently small that the last
estimate of Lemma~\ref{aux} gives \eqref{smalldata} whenever it
applies. For $T>1$, splitting the integral at $h=T$ gives
\begin{equation*}
 \int_X(b/m)^n\log^\ell(e+b/m)\,\dmu
 \le C_m K_0\log^{\ell-q}(e+T)
       +(T/m)^n\log^\ell(e+T/m)\,\mu\{b>0\}.
\end{equation*}
Take $T$ large and then $\sigma$ small to make each term at most
$1/2$. The integral also bounds $\|b/m\|_{L^n}^n$.
\end{proof}

We give one immediate application. With our assumptions on $\chi$,
including the case of an indefinite form, we have
\begin{equation}\label{osc}
 -U\le u\le0
\end{equation}
for a constant $U\ge1$ depending only on the fixed data. Indeed,
$\Delta_\omega u\ge-\tr A_0\ge-C$ implies $P_1 u\ge u-C$, where
$P_s=\exp(s\Delta_\omega)$ is the heat operator in \eqref{defS}.
At a point where $u=0$ we obtain $P_1(-u)\le C$. The heat kernel
at time one has a strictly positive minimum on the compact connected
manifold, so $\|u\|_{L^1}\le C$. In Corollary~\ref{small} take
$\eps=\delta$ as in
\eqref{margin}. Choose $T$ so that $\mu\{u<-T\}\le\sigma$. Let $b$
be $h$ times a smooth cutoff which vanishes on $\{u\ge-T\}$ and
equals one on $\{u\le-T-1\}$. At a maximum of $P-u$ we have
\begin{equation*}
 A_u\ge A_0-\alpha I+Q.
\end{equation*}
Since $A_0-\alpha I\in\Gamma$, ellipticity, \eqref{inc} and
\eqref{auxdet} imply $h>b$ there. Thus $\max_X(P-u)\le T+1$,
which proves \eqref{osc}.

\section{Heat regularization of admissible potentials}\label{sec:heat}

We first study the effect of the scalar heat equation on the
admissibility condition. In the case of plurisubharmonic functions
there is a long history of using regularization to obtain smooth
approximations with a small loss of positivity. In particular, in the
estimates for Demailly's regularization in \cite[(1.7) to (1.9)]{BD},
a derivative with respect to the logarithm of the smoothing radius
occurs in the error. A related phenomenon occurs for the heat
equation on a general cone. We give the argument since it yields
an estimate also for the right hand side of the equation.

\para{The complex Hessian along the heat flow}
Let $\nabla$ denote the Levi-Civita connection of $\omega$. We use
the same normalization for the Laplacian on tensors and on functions.
Thus, in a unitary frame normal at the point in question, for any function $v$
\begin{equation*}
 \Delta^\nabla v=\frac12\sum_p
   \big(\nabla_p\nabla_{\bar p}v+\nabla_{\bar p}\nabla_pv\big).
\end{equation*}

\begin{lem}\label{heatcomm}
For any smooth real function $v$ we have
\begin{equation}\label{commute}
 \big|\mathcal{D}(\Delta_\omega v)-\Delta^\nabla(\mathcal{D}v)\big|\le C|\mathcal{D}v|,
\end{equation}
where $C$ depends only on the curvature of $\omega$.
\end{lem}

\begin{proof}
Choose holomorphic normal coordinates at a point. Since the first
derivatives of the metric vanish there, the $i\bar j$ entry of
$\mathcal{D}(\Delta_\omega v)$ is
\begin{equation*}
 \sum_p\partial_i\partial_{\bar j}\partial_p\partial_{\bar p}v
 +\sum_{p,q}(\partial_i\partial_{\bar j}g^{p\bar q})v_{p\bar q}.
\end{equation*}
The first term is $\sum_p\partial_p\partial_{\bar p}v_{i\bar j}$.
It differs from the corresponding entry of $\Delta^\nabla(\mathcal{D}v)$
only by curvature terms linear in $v_{p\bar q}$. This proves
\eqref{commute}. See also \cite[(2.2)]{CN} for the curvature formula.
\end{proof}

\para{The heat average}
Recall that $\av$ denotes the average \eqref{defS}, with $0<t\le1$
and $N\ge1$. In the following proposition we need only a bound for
$u$ and the assumption $A_u\in\Gamma$.

\begin{prop}\label{heat}
Let $u$ be smooth with $A_u\in\Gamma$ and $-U\le u\le0$. There
is a constant $C$ depending only on $X,\omega,\chi,\Gamma,U$ such
that
\begin{equation}\label{avcone}
 A_{\av u}+(C/N)I\in\Gamma .
\end{equation}
If $h=F(A_u)$, then
\begin{equation}\label{avF}
 F\big(A_{\av u}+(C/N)I\big)\ge \av h .
\end{equation}
In particular,
\begin{equation}\label{avL}
 L(\av u-u)\ge\av h-h-(C/N)\T .
\end{equation}
Neither the determinant bound nor the entropy bound is needed here.
\end{prop}

\begin{proof}
We first assume $\Gamma\ne\Gamma_1$. In
this case we have
\begin{equation}\label{pointed}
 |A|\le C_\Gamma\tr A,\qquad A\in\Gamma .
\end{equation}
Otherwise the closure of the eigenvalue cone contains a nonzero
vector of trace zero, by taking a limit on the unit sphere. All its
permutations lie in the closed cone, and their sum is zero. Hence
the negatives of the permutations also lie in the closed cone.
Their span contains every difference of two coordinate vectors.
Indeed, two unequal entries can be assigned to any given pair of
coordinates and interchanged. Thus the closed cone contains the
entire trace-zero hyperplane. Adding a positive multiple of the
identity to any point in this hyperplane gives an interior point of
the cone, contrary to $\Gamma\ne\Gamma_1$.

\smallskip
Write $u_s=P_su$ and $M_s=A_{u_s}$. Choose $K$ so that
$K\ge1+\sup_X|\tr A_0|$. The positive solution of the scalar heat equation
\begin{equation}\label{zs}
 z_s=P_s(\Delta_\omega u+K)=\partial_s u_s+K
\end{equation}
satisfies $z_s\ge1$ and $z_0\ge 1+\tr A_u$.
Since $\partial_s u_s=\Delta_\omega u_s$, Lemma~\ref{heatcomm}
and the fixed bound on $\Delta^\nabla A_0$ give
\begin{equation}\label{curve}
 |(\partial_s-\Delta^\nabla)M_s|\le C(1+|M_s|).
\end{equation}

\smallskip
Put $m_s=(1+|M_s|^2)^{1/2}$. By convexity of this function of
$M_s$ and \eqref{curve},
$(\partial_s-\Delta_\omega)m_s\le Cm_s$. From \eqref{pointed}
we have $m_0\le C z_0$. Since $(\partial_s-\Delta_\omega)(e^{-Cs}m_s)\le0$, the scalar
maximum principle gives $m_s\le C z_s$ for $0\le s\le1$. It follows that
for a fixed sufficiently large $C_1$, the corrected tensor
\begin{equation}\label{correction}
 T_s=M_s+C_1s z_s I
\end{equation}
satisfies
\begin{equation}\label{tensor}
 (\partial_s-\Delta^\nabla)T_s\ge I.
\end{equation}
Indeed the added term contributes exactly $C_1z_s I$.

\smallskip
We verify that $T_s$ stays in $\Gamma$ by the tensor maximum
principle. For related arguments in the positive cone see
\cite{NT,GL}. At a first boundary point
$(x_0,s_0)$ take a supporting Hermitian matrix $P$ such that
$\tr(PT_{s_0}(x_0))=0$ and $\tr(PQ)\ge0$ on $\Gamma$. Since
$\Gamma$ contains the positive cone, $P$ is positive semidefinite
and we may normalize $\tr P=1$. Extend $P$ from $x_0$ by parallel
transport along the radial geodesics from $x_0$, independently
of $s$. Since parallel transport is unitary, the supporting
inequality is preserved. At $x_0$ we have $\nabla P=0$ and
$\Delta^\nabla P=0$, since the first and second covariant
derivatives along each radial geodesic vanish there. Thus at
the first zero of $\tr(PT_s)$,
\begin{equation*}
 0\ge(\partial_s-\Delta_\omega)\tr(PT_s)
 =\tr\big(P(\partial_s-\Delta^\nabla)T_s\big)\ge1 ,
\end{equation*}
a contradiction.

\smallskip
By concavity of $F$, the terms in $\Delta_\omega F(T_s)$ which are
quadratic in $\nabla T_s$ are nonpositive. Indeed, along each
geodesic we may differentiate in a parallel unitary frame
since $F$ is unitarily invariant. Summing the resulting real
second derivative inequalities gives
\begin{equation*}
 (\partial_s-\Delta_\omega)F(T_s)
 \ge\tr\big(B(T_s)(\partial_s-\Delta^\nabla)T_s\big)\ge0 .
\end{equation*}
Consequently $F(T_s)\ge P_s h$.

\smallskip
When $\Gamma=\Gamma_1$ the trace alone determines admissibility.
The identity
\begin{equation*}
 \tr M_s=P_s\tr A_u+\tr A_0-P_s\tr A_0
\end{equation*}
shows that $\tr T_s\ge P_s\tr A_u>0$ after increasing $C_1$,
since $|\tr A_0-P_s\tr A_0|\le Cs$. By \eqref{inf}, every $B(A)$
pairs nonnegatively with $\Gamma_1$ and is therefore
a positive multiple of the identity. Formula \eqref{inf} implies
$F$ is a fixed positive multiple of the trace. Thus $F(T_s)\ge P_s h$
also in this case.

\smallskip
To finish the proof, the correction in \eqref{correction} must be
estimated uniformly as the lower endpoint of the time interval
approaches zero. From \eqref{zs},
\begin{equation}\label{collapse}
 \begin{split}
 \frac1N\int_{t e^{-N}}^t s z_s\,\frac{ds}{s}
 &=\frac{P_tu-P_{t e^{-N}}u+Kt(1-e^{-N})}{N}\\
 &\le\frac{U+K}{N}.
 \end{split}
\end{equation}
The average of $T_s$ belongs to $\Gamma$ by convexity. It equals
$A_{\av u}$ plus the averaged scalar correction times $I$. Increasing
its scalar correction to $C/N$ proves \eqref{avcone}. Jensen's
inequality and the monotonicity of $F$ give \eqref{avF}.
Finally \eqref{support} implies \eqref{avL}.
\end{proof}

It is instructive to compare the correction in \eqref{correction}
with the corresponding estimate for positive currents on a compact
K\"ahler manifold. If $T$ is a positive $(1,1)$-current with trace
measure $\rho$, the Hodge heat flow of $T$ is bounded below by
$-Cs e^{Cs}(P_s\rho)\omega$, with compatible normalizations of the
two heat operators. See \cite[Lemma 5.66.1]{Po}. For
$\Gamma\ne\Gamma_1$, \eqref{pointed} controls the entire matrix
by its trace even when some eigenvalues are negative.
The integration in \eqref{collapse} gives a uniform bound for the
averaged correction even when the initial trace is large.

\smallskip
We now construct a comparison function close to $u$ in the uniform
norm. In the regularization of Xu \cite[(7), (8) and Theorem 1.4]{Xu},
the heat equation gives an obstacle. One takes its admissible
envelope and approximates the envelope by solutions of a penalized
equation. Here a constant rescaling of the average in \eqref{defS}
gives the admissible comparison function directly.

\begin{prop}\label{comparison}
Let $u$ satisfy \eqref{PDE}, \eqref{det} and \eqref{entropy}.
For any $0<\eta\le1$ there are $\kappa>0$, $N>2\kappa$ and $0<t\le1$,
depending only on $\eta$ and the fixed data, such that
\begin{equation}\label{v}
 v=(1-\kappa/N)\av u
\end{equation}
is admissible, has $C^2$ norm bounded in terms of the same data, and
satisfies
\begin{equation}\label{vcontrol}
 \|v-u\|_{L^\infty}\le\eta .
\end{equation}
Moreover,
\begin{equation}\label{vstrong}
 L(v-u)\ge (1-\kappa/N)\av h-h+(\kappa\delta/N)\T .
\end{equation}
\end{prop}

\begin{proof}
Choose $\kappa\delta\ge C$ with $C$ as in \eqref{avcone}. We have
\begin{equation*}
 A_v=(1-\kappa/N)\big(A_{\av u}+(C/N)I\big)
     +(\kappa/N)A_0-(1-\kappa/N)(C/N)I .
\end{equation*}
The sum of the last two terms remains in $\Gamma$ even after
subtracting $(\kappa\delta/N)I$, by \eqref{margin}. This proves
admissibility. Pairing with $B$ and using \eqref{inf} and
\eqref{avF} gives \eqref{vstrong}.

\smallskip
We have $-U\le v\le0$. Since $\Delta_\omega u\ge-K$ we have
$P_su-u\ge-Ks$. By Stokes' theorem,
\begin{equation}\label{invariant}
 \int_X P_su\,\dmu=\int_Xu\,\dmu .
\end{equation}
It follows that the positive and negative parts of $\av u-u$
have equal integrals. Averaging the lower bound gives
\begin{equation}\label{Lone}
 \av u-u\ge-Kt/N,\qquad \|\av u-u\|_{L^1}\le 2Kt/N .
\end{equation}
Fix $N>2\kappa$ so large that $(K+\kappa U)/N<\eta/8$.
It follows that $v-u\ge-\eta/8$ and $0\le v-\av u\le\eta/8$.
In particular
\begin{equation}\label{measure}
 \mu\{v-u>\eta/4\}\le Ct/(N\eta).
\end{equation}

It remains to bound $v-u$ from above. This is a one-sided stability
estimate at a fixed tolerance. Choose $0<\theta<1$ with
$\theta(U+\delta)<\eta/4$, and then choose $t$ so small that
the right hand side of \eqref{measure} is at most the $\sigma$ of
Corollary~\ref{small} for $\eps=\theta\delta$. Take $b$ equal to
$h$ times a smooth cutoff in $v-u$ which is zero for $v-u\le\eta/4$
and one for $v-u\ge\eta/2$. Let $P$ be given by that corollary.

\smallskip
If $\sup_X(v-u)>\eta$, the maximum of
\begin{equation*}
 (1-\theta)v-u+P
\end{equation*}
is greater than $3\eta/4$. At a maximum point we then have
$v-u>\eta/2$ and hence $b=h$. On the other hand,
\begin{equation*}
 A_u\ge (1-\theta)A_v+\theta A_0-\alpha I+Q ,
 \qquad Q=\alpha I+\mathcal{D}P.
\end{equation*}
Since $\alpha\le\theta\delta$, the sum preceding $Q$ belongs to
$\Gamma$. As in the proof of \eqref{osc}, this implies $h>b$, a
contradiction.

\smallskip
Finally the usual interior estimates for the scalar heat equation
give $\|P_su\|_{C^2}\le CU/s$ for $0<s\le1$. Hence
$\|v\|_{C^2}\le CUe^N/t$. Both $N$ and $t$ were fixed using only
$\eta$ and the zeroth order data.
\end{proof}

\section{A differential inequality for the gradient}\label{sec:grad}

We derive a pointwise differential inequality on $X$. We shall
later add auxiliary potentials to the function being maximized,
and its maximum may then occur at a different point.
Put $g=|\nabla h|$ and
\begin{equation*}
 G=1+|\nabla u|^2.
\end{equation*}
We begin with the product calculation in \cite[(3.9), (3.10)]{GS}.
It is important to keep the term $\sqrt G\,|\nabla h|$, since
estimating it by a multiple of $G$ would change the dependence on
the derivative of $h$.

\begin{lem}\label{product}
In a unitary frame at a point diagonalizing $A_u$, with $B_i$ the
corresponding eigenvalues of $B$, one has
\begin{equation}\label{boch}
 e^{-\xi}L(e^\xi G)\ge G(L\xi-C_0\T)-2\sqrt G\,g
                         -2\sum_iB_i|u_i|^2|\xi_i|^2 .
\end{equation}
The constant $C_0$ depends only on the background geometry and $\chi$.
\end{lem}

\begin{proof}
Choose holomorphic normal coordinates at the point such that
$A_u$ is diagonal. Differentiating the equation gives
\begin{equation*}
 \sum_i B_i u_{i\bar i p}=h_p-\sum_i B_i\partial_p\chi_{i\bar i}.
\end{equation*}
In the calculation of $LG$ the third derivatives of $u$ occur in
exactly this combination. In fact, writing subscripts for ordinary
derivatives at the point, we have
\begin{equation*}
 LG=\sum_{i,p}B_i\big(|u_{pi}|^2+|u_{p\bar i}|^2\big)
   +2\operatorname{Re}\sum_{i,p}B_i u_{i\bar i p}\overline{u_p}
   +O(G\T).
\end{equation*}
The last term comes from the second derivatives of the metric.
Since the first derivatives of $\chi$ are bounded, we obtain
\begin{equation}\label{LG}
 LG\ge\sum_{i,p} B_i\big(|u_{pi}|^2+|u_{p\bar i}|^2\big)
       -CG\T-2\sqrt G\,g .
\end{equation}
Put $d_i=u_{i\bar i}$. Since $u_{i\bar p}=-\chi_{i\bar p}$ for
$p\ne i$, we have
\begin{equation}\label{Gi}
 G_i=\sum_p u_{pi}\overline{u_p}+d_i u_i-\sum_{p\ne i}\chi_{i\bar p}u_p .
\end{equation}
By the product rule,
\begin{equation*}
 e^{-\xi}L(e^\xi G)=LG+GL\xi+G|\nabla\xi|_B^2
                   +2\operatorname{Re}\sum_i B_i G_i\overline{\xi_i}.
\end{equation*}
For each $i$ the pure second derivatives in \eqref{LG} combine with
the first sum in \eqref{Gi} and $(G-1)|\xi_i|^2$ to give
$\sum_p|u_{pi}+u_p\xi_i|^2$. The remaining $|\xi_i|^2$ controls the
last sum in \eqref{Gi}, since
\begin{equation*}
 2|\xi_i|\,\bigg|\sum_{p\ne i}\chi_{i\bar p}u_p\bigg|
 \le|\xi_i|^2+CG .
\end{equation*}
Finally, half of the mixed derivative term suffices to estimate
the diagonal contribution,
\begin{equation*}
 \tfrac12 d_i^2+2d_i\operatorname{Re}(u_i\overline{\xi_i})
 \ge-2|u_i|^2|\xi_i|^2 .
\end{equation*}
This gives \eqref{boch}.
\end{proof}

Fix $a,\beta\ge1$ for the moment. Let $v$ be given by
Proposition~\ref{comparison} with $\eta=\beta^{-1}$. Write
$w=v-u+\beta^{-1}$ and, following \cite[(3.11)]{GS}, set
\begin{equation}\label{w}
 \xi=-au+\beta w^2 .
\end{equation}
Thus $b=2\beta w$ takes values in $[0,4]$, regardless of $\beta$.
In a unitary frame write $W=(w_i\overline{w_j})$.

\begin{lem}\label{first}
Suppose $2a\delta\ge1$. The potentials $u_s=u+s\xi$ are admissible for
$0\le s\le1/(a+4)$. Their first variation satisfies
\begin{equation}\label{varxi}
 \begin{split}
 L\xi\ge{}&(2a\delta-1)\T+(2\beta-1)|\nabla w|_B^2\\
 &+\Rk(|\nabla w|^2)+b F(A_v)-(a+b)h .
 \end{split}
\end{equation}
\end{lem}

\begin{proof}
The complex Hessian of $\beta w^2$ is $b\mathcal{D}w+2\beta W$.
In particular
\begin{equation}\label{path}
 A_{u_s}=(1-s(a+b))A_u+s\big(aA_0+bA_v+2\beta W\big).
\end{equation}
Both coefficients are nonnegative, and the matrix in parentheses
is admissible since $a>0$, $A_0,A_v\in\Gamma$ and $W$ is positive
semidefinite. To estimate the derivative at zero, decompose this
matrix as
\begin{equation}\label{split}
 a(A_0-2\delta I)+bA_v+(2a\delta-1)I
                  +(2\beta-1)W+(I+W).
\end{equation}
The derivative of $F(A_{u_s})$ at $s=0$ is $L\xi$.
The first term on the right of \eqref{path} contributes $-(a+b)h$.
Pair \eqref{split} with $B$ and apply \eqref{inf} to $A_0-2\delta I$,
$A_v$ and $I+W$. The last pairing is at least
$F(I+W)=\Rk(|\nabla w|^2)$, giving \eqref{varxi}.
\end{proof}

\smallskip
Since $b\ge0$, the term $bF(A_v)$ can be discarded.
The two parts of $2\beta W$ in \eqref{split} serve different
purposes. We use $(2\beta-1)W$ to absorb the last sum in
\eqref{boch}. The remaining $W$ is paired with one copy of $I$
from the strict admissibility of $\chi$. This pairing is essential
for $F_k$ with $k>1$, since $W$ alone has vanishing $k$-Hessian.

\begin{prop}\label{bern}
The constants $a,\beta$ and the parameters of the heat average
can be fixed by the zeroth order data so that $H=e^\xi G$ satisfies
$G\le H\le CG$ and, everywhere on $X$,
\begin{equation}\label{master}
 LH\ge (cH-C)\T+cH\Rk(H)-ChH-C\sqrt H\,g .
\end{equation}
\end{prop}

\begin{proof}
Since $\xi_i=-au_i+bw_i$ and $0\le b\le4$,
\begin{equation}\label{cost}
 \begin{split}
 2|u_i|^2|\xi_i|^2
 &\le 4a^2|u_i|^4+64G|w_i|^2\\
 &\le (16a^2+64)G|w_i|^2+64a^2|v_i|^4 .
 \end{split}
\end{equation}
Indeed, either $|u_i|\le2|w_i|$ or $|u_i|\le2|v_i|$.
Choose $2a\delta\ge C_0+4$ and then $2\beta\ge16a^2+66$.
Only after these choices do we fix $N$ and $t$ in
Proposition~\ref{comparison}. It follows that the last term of \eqref{cost},
after summation with weights $B_i$, is at most $C\T$. In particular,
even a large bound for $\|\nabla v\|_{L^\infty}$ gives a term with
no factor $G$.
Inserting \eqref{varxi} and \eqref{cost} into \eqref{boch} gives
\begin{equation}\label{beforeR}
 e^{-\xi}LH\ge (3G-C)\T+G\Rk(|\nabla w|^2)
                       -(a+4)hG-2\sqrt G\,g .
\end{equation}
We have $0\le\xi\le aU+4$ and $H\le C(1+|\nabla w|^2)$, since
$\|\nabla v\|_{L^\infty}$ is fixed. If $H\ge 2C$ then
$|\nabla w|^2\ge H/(2C)$ and concavity gives
$\Rk(|\nabla w|^2)\ge\Rk(H)/(2C)$. For bounded $H$ use $\Rk(0)>0$.
Multiplying by $e^\xi$ proves \eqref{master}.
\end{proof}

\section{Integral bounds for the derivative}\label{sec:tails}

We can now handle the two terms involving $h$ and $g=|\nabla h|$
in \eqref{master}. Let $H$ be as in Proposition~\ref{bern}. Put $M=\max_XH$ and
$\Omega=\{H\ge M/2\}$. Choose a fixed smooth function
$\rho\colon[0,\infty)\to[0,1]$, vanishing on $[0,1]$ and equal to one
on $[2,\infty)$. For a small constant $\tau>0$ set
\begin{equation}\label{threshold}
 T_0=\tau\Rk(M),\qquad T_1=\tau\sqrt M\,\Rk(M).
\end{equation}
We shall use the two smooth functions
\begin{equation}\label{parts}
 f_0=h\rho(h/T_0),\qquad f_1=g\rho(g/T_1).
\end{equation}
The second cutoff vanishes near the zero set of $g=|\nabla h|$.
On $\Omega$ we have $\Rk(H)\ge\Rk(M)/2$. Thus the contributions
of $h-f_0$ and $g-f_1$ to \eqref{master} are bounded by
$C\tau H\Rk(H)$. Fix $\tau$ so small that they are absorbed. On
$\Omega$ we obtain
\begin{equation}\label{high}
 LH\ge(cH-C)\T-CM f_0-C\sqrt M\,f_1 .
\end{equation}

\begin{lem}\label{reduce}
Suppose there is a smooth $\psi_1\le0$ with
$L\psi_1\ge f_1-a_1\T$ and $\|\psi_1\|_{L^\infty}\le b_1$, where $a_1,b_1\ge0$.
Then
\begin{equation}\label{red}
 \sqrt M\le C(1+a_1+b_1).
\end{equation}
The constant is independent of $M,a_1,b_1$ and the derivatives of $h$.
\end{lem}

\begin{proof}
By \eqref{Rbounds}, $T_0$ tends to infinity with $M$. In view of
\eqref{entropy} the measure of $\{f_0>0\}$ therefore tends to zero
uniformly. Fix $\eps>0$. For $M$ sufficiently large
Corollary~\ref{small} gives $-\eps\le \psi_0\le0$ such that
\begin{equation*}
 L\psi_0\ge f_0-\eps\T .
\end{equation*}
Take $A$ larger than the constant $C$ in the two negative terms
involving $f_0$ and $f_1$ in \eqref{high}. Consider the function
\begin{equation}\label{testplus}
 \Psi=H+AM \psi_0+A\sqrt M\,\psi_1 .
\end{equation}
If its maximum lies in $\Omega$, we have at this point
\begin{equation*}
 0\ge L\Psi\ge\big(cM/2-C-AM\eps-A\sqrt M\,a_1\big)\T .
\end{equation*}
If the maximum lies outside $\Omega$, then $\max_X\Psi\le M/2$
since both added functions are nonpositive. Comparing with the value
of $\Psi$ at a maximum of $H$ gives
\begin{equation*}
 M/2\le AM\eps+A\sqrt M\,b_1 .
\end{equation*}
Choose $\eps$ so that $A\eps<\min\{c,1\}/4$. In either case this
proves \eqref{red}. The threshold for $M$ in the application of
Corollary~\ref{small} is now fixed by the zeroth order data, so a
larger constant suffices for the remaining values of $M$.
\end{proof}

\begin{proof}[Proof of Theorem~\ref{general}]
If $p=\infty$, either $\|\nabla h\|_{L^\infty}\ge T_1$, which implies
the result, or $f_1=0$. In the second case use $\psi_1=0$ in
Lemma~\ref{reduce} to bound $M$.

\smallskip
For $n<p<\infty$, on the support of $f_1$ we have
$g^n\le g^p T_1^{n-p}$. Hence
\begin{equation}\label{tailmass}
 \|f_1\|_{L^n}\le m_1=D_p^{p/n}T_1^{1-p/n}.
\end{equation}
Apply Lemma~\ref{aux} to $f_1$ with $m=m_1$. Since
$D_p/m_1=(T_1/D_p)^{p/n-1}$, the upper bound in \eqref{Rbounds}
gives
\begin{equation*}
 a_1+\|\psi_1\|_{L^\infty}\le C_p m_1\log(e+M).
\end{equation*}
We may assume $\sqrt M$ is larger than twice the constant in
\eqref{red}. Applying that inequality with $b_1=\|\psi_1\|_{L^\infty}$ gives
\begin{equation*}
 \sqrt M\le C_p D_p^{p/n}
 \big(\sqrt M\,\Rk(M)\big)^{1-p/n}\log(e+M).
\end{equation*}
Raising to the power $n/p$ and collecting the powers of $M$ gives
\begin{equation}\label{finalM}
 \sqrt M\,\Rk(M)^{1-n/p}\le C_pD_p\log^{n/p}(e+M).
\end{equation}
Since $\Rk(M)\ge c_0$, this implies $M^{1/4}\le C_pD_p$, so
$\log(e+M)\le C_p\log(e+D_p)$. Finally $Y^2\le M$ and $\Rk$ is
nondecreasing. This proves \eqref{profileestimate}.
\end{proof}

\para{The estimate in the Hessian measure}
For the proof of Theorem~\ref{weightmeasure} it is useful to return
to Lemma~\ref{reduce}. In fact, the two norms in Lemma~\ref{aux}
play quite different roles. The $L^n$ norm occurs as a factor,
whereas the higher norm occurs only under a logarithm. We can
therefore afford to use a much rougher bound for the latter.

\begin{proof}[Proof of Theorem~\ref{weightmeasure}]
Put $T=|\nabla\log f|$, so that $kg=hT$, and write $d=2n-k$.
The following factorization explains the restriction $s>d$,
\begin{equation}\label{factor}
 (hT)^n=(T^s h^k)^{n/s}
            (h^{2n})^{(n-k)/s}(h^n)^{1-d/s}.
\end{equation}
The exponents of the three factors add up to one. A factor with
exponent zero is omitted. Since $\|h\|_{L^n}$ is bounded, H\"older's
inequality gives
\begin{equation*}
 \|g\|_{L^n}\le C W_s\|h\|_{L^{2n}}^{\,2(n-k)/s}.
\end{equation*}
The Sobolev inequality in real dimension $2n$ gives
$\|h\|_{L^{2n}}\le C(1+\|g\|_{L^n})$. Since $2(n-k)/s<1$, we obtain,
with $\nu=s/(s+2k-2n)$,
\begin{equation}\label{weightedn}
 1+\|g\|_{L^n}+\|h\|_{L^{2n}}\le C_s W_s^\nu .
\end{equation}

For a higher norm use $kg=(Th^{k/s})h^{1-k/s}$. This gives
\begin{equation*}
 \|g\|_{L^r}\le C W_s\|h\|_{L^{2n}}^{\,1-k/s},
 \qquad \frac1r=\frac1s+\frac{1-k/s}{2n}.
\end{equation*}
Here $r>n$ precisely because $s>d$. Now apply Lemma~\ref{aux}
to $b=f_1\le g$ with $m=C_sW_s^\nu$ from \eqref{weightedn}.
By \eqref{logcost} with $p=r$, we can take
$a_1+b_1\le C_sW_s^\nu\log(e+W_s)$ in Lemma~\ref{reduce}. This
proves \eqref{weighted}.

\smallskip
Suppose next that $q(1-d/s)>n$. We will use the last assertion of
Lemma~\ref{aux}. Fix $n<\ell<q(1-d/s)$, and put $V=T/W_s$. We
claim that
\begin{equation}\label{weightedlog}
 \int_X (g/W_s^\nu)^n\log^\ell(e+g/W_s^\nu)\,\dmu\le C_s .
\end{equation}
Indeed, $\nu\ge1$ and $\int_X V^s h^k\,\dmu\le1$. Where
$V>\max\{1,h\}$ the integrand in \eqref{weightedlog} is at most
\begin{equation*}
 C h^k V^{2n-k}\log^\ell(e+V)\le C_s h^k V^s .
\end{equation*}
On the complement the logarithm is bounded by $C\log(e+h)$.
Use the factorization \eqref{factor} with $V$ in place of $T$ and
include the logarithm in the last factor. Its required power is
$\ell/(1-d/s)<q$. By H\"older's inequality and \eqref{entropy} the
integral over this part is at most
\begin{equation*}
 C_s W_s^{\,n(1-\nu)}\|h\|_{L^{2n}}^{\,2n(n-k)/s}\le C_s ,
\end{equation*}
by \eqref{weightedn} and $1-\nu+2\nu(n-k)/s=0$. This proves
\eqref{weightedlog}. Taking a sufficiently large fixed multiple
of $W_s^\nu$ for $m$ now gives $a_1+b_1\le C_sW_s^\nu$, as desired.

\smallskip
If $\|h\|_{L^{n+\eps}}$ is bounded, \eqref{entropy} holds for any
finite $q$. Choose $q$ after fixing $s$. For $s=\infty$ one simply
uses $f_1\le g\le k^{-1}h\|T\|_{L^\infty}$. The last assertion of
Lemma~\ref{aux} applies with $\ell=q$ and $m=C(1+\|T\|_{L^\infty})$ by
\eqref{entropy}. This proves the last assertion by Lemma~\ref{reduce}.

\smallskip
Finally, when $k=n$ we have
$\nu=1$ and $\|h\|_{L^{n(1+\eps)}}=\|f\|_{L^{1+\eps}}^{1/n}$.
This proves Corollary~\ref{MAcor}, since the argument above applies
also to $k=n=1$.
\end{proof}

\begin{rem}\label{linear}
For $k=1$ the equation is linear. In this case one can omit the
logarithm in \eqref{kfinite} directly. In fact
$\Delta_\omega u=nh-\tr A_0$. Applying $\nabla$ to
$u=P_tu-\int_0^t P_s\Delta_\omega u\,ds$ gives
\begin{equation*}
 \|\nabla u\|_{L^\infty}\le Ct^{-1/2}\|u\|_{L^\infty}+
                  C_pD_p t^{1-n/p},\qquad 0<t\le1 .
\end{equation*}
Indeed the Bochner formula and the lower Ricci curvature bound
give $|\nabla P_s b|\le e^{Cs}P_s|\nabla b|$. To see this, apply
the maximum principle to $(|\nabla P_s b|^2+\eps^2)^{1/2}$ and
let $\eps$ decrease to zero. The
scalar heat kernel is bounded by $Cs^{-n}$ for $0<s\le1$. Thus
$\|\nabla P_s b\|_{L^\infty}\le C_p s^{-n/p}\|\nabla b\|_{L^p}$.
Taking $t=D_p^{-2/(3-2n/p)}$ gives the power $1/(3-2n/p)$.
The same proof applies to the linear equation in the introduction,
since the constant $c$ disappears on differentiation.
\end{rem}

\section{The critical exponents}\label{sec:critical}

At $p=n$ the power of $T_1$ in \eqref{tailmass} is zero. There is
still an estimate if one strengthens the integrability assumption by
a logarithm. The same question arises for the Hessian measure at
$s=2n-k$. We treat both cases here.

\smallskip
For $a>1-1/n$ set
\begin{equation*}
 \Lambda(t)=\log(e+t)\big(\log\log(e^e+t)\big)^a,\qquad t\ge0 .
\end{equation*}
For a nonnegative function $g$ let $[g]$ be the infimum of all $D>0$
such that $\|(g/D)\Lambda(g/D)\|_{L^n}\le\nobreak 1$.

\begin{thm}\label{critical}
Under the assumptions of Theorem~\ref{general} we have
\begin{equation}\label{criticalgrad}
 \|\nabla u\|_{L^\infty}\le C_a\big(1+[|\nabla h|]\big).
\end{equation}
For the $k$-Hessian equation of Theorem~\ref{thk}, put
$T=|\nabla\log f|$ and $d=2n-k$. Then
\begin{equation}\label{critweighted}
 \|\nabla u\|_{L^\infty}
 \le C_a\bigg\{1+\bigg(\int_X T^{d}\Lambda(T)^k f\,\dmu\bigg)^{1/k}\bigg\}.
\end{equation}
\end{thm}

When $k=n$, the weight on $T^n$ in \eqref{critweighted} is
\begin{equation*}
 \log^n(e+T)\big(\log\log(e^e+T)\big)^r,\qquad r>n-1 .
\end{equation*}
For every fixed $r$ this is of smaller order, as $T\to\infty$,
than $\log^b(1+T)$ for any $b>n$, the weight in
\cite[Theorem 3.1]{Liu}. This comparison concerns the same
logarithmic derivative in the same measure. Even when $k=n$,
\eqref{identity} by itself does not relate the two logarithms in
\eqref{criticalgrad} and \eqref{critweighted}. We give the details
of the passage from one to the other.

\begin{proof}
We first show that if $b\ge0$ is smooth and $\|b\Lambda(b)\|_{L^n}\le1$,
there exists a smooth function $-C_a\le P\le0$ satisfying
\begin{equation}\label{orlicz}
 LP\ge b-C_a\T .
\end{equation}
The point is to apply \eqref{logcost} separately on sets where
$\log(e+b)$ has a given order of magnitude. Take a nonnegative
smooth partition of unity on $[1,\infty)$ with functions $\rho_j$
supported in $[2^{j-1},2^{j+1}]$ relative to this interval, $j\ge0$.
Let $b_j=b\rho_j(\log(e+b))$. Only finitely many $b_j$ are nonzero
for each smooth $b$. Since $\log\log(e^e+b)$ is comparable to $1+j$
on the support of $b_j$, we have
\begin{equation}\label{bands}
 \sum_j2^{jn}(1+j)^{an}\|b_j\|_{L^n}^n\le C_a .
\end{equation}
Apply Lemma~\ref{aux} with $p=\infty$ and
$m_j=\|b_j\|_{L^n}+e^{-2^j}$. Since $\|b_j\|_{L^\infty}\le\exp(2^{j+1})$,
the logarithm in \eqref{logcost} is at most $C2^j$. Thus we obtain
$P_j\le0$ with
\begin{equation*}
 LP_j\ge b_j-C2^jm_j\T,\qquad \|P_j\|_{L^\infty}\le C2^jm_j .
\end{equation*}
For $n>1$, H\"older's inequality gives
\begin{equation*}
 \sum_j2^j\|b_j\|_{L^n}
 \le\bigg(\sum_j2^{jn}(1+j)^{an}\|b_j\|_{L^n}^n\bigg)^{1/n}
 \bigg(\sum_j(1+j)^{-an/(n-1)}\bigg)^{(n-1)/n}.
\end{equation*}
The last series converges precisely for $a>1-1/n$.
For $n=1$ the second factor is interpreted as
$\sup_j(1+j)^{-a}$, and the bound follows directly from \eqref{bands}.
As
$\sum_j2^je^{-2^j}<\infty$, the sum of $P_j$ over the nonzero
$b_j$ proves \eqref{orlicz}.

\smallskip
Now put $g=|\nabla h|$, $m=1+[g]$ and $b=f_1/m$ with $f_1$ as
in \eqref{parts}. Since $0\le f_1\le g$ and $\Lambda$ is increasing,
\eqref{orlicz} applies. Taking $\psi_1=mP$ in Lemma~\ref{reduce}
gives \eqref{criticalgrad}.

\smallskip
We turn to \eqref{critweighted}. It suffices to estimate
$Z=\|g\Lambda(g)\|_{L^n}$, since $[g]\le\max\{1,Z\}$. Write
\begin{equation*}
 I=\int_X T^d\Lambda(T)^k h^k\,\dmu .
\end{equation*}
We first observe that
\begin{equation}\label{weightedSob}
 \|h\Lambda(h)\|_{L^{2n}}\le C_a(1+Z).
\end{equation}
Indeed $\|h\Lambda(h)\|_{L^n}$ is bounded by \eqref{entropy}, since
$q>n$, and $(t\Lambda(t))'\le C_a\Lambda(t)$. Where $g\ge h$,
$g\Lambda(h)\le g\Lambda(g)$, while on the complement
$g\Lambda(h)\le h\Lambda(h)$. The Sobolev inequality applied to
$h\Lambda(h)$ proves \eqref{weightedSob}.

\smallskip
We split the integral of $(g\Lambda(g))^n$ according to the relative
sizes of $h$ and $T$. On the set $h>\max\{1,T^4\}$, the identity
$kg=hT$ gives $g\Lambda(g)\le C_a h^{4/3}$. Hence the contribution
of this set is at most
\begin{equation*}
 C_a\int_X h^{4n/3}\,\dmu
 \le C_a\|h\|_{L^n}^{2n/3}\|h\|_{L^{2n}}^{2n/3}
 \le C_a(1+Z)^{2n/3}.
\end{equation*}
On the set $T>\max\{1,h^2\}$ we have
$\Lambda(g)\le C_a\Lambda(T)$ and
$h\Lambda(T)\le T^{1/2}\Lambda(T)\le C_a T$.
Consequently
\begin{equation*}
 (g\Lambda(g))^n
 \le C_a T^d h^k\Lambda(T)^k
        \bigg(\frac{h\Lambda(T)}{T}\bigg)^{n-k}
 \le C_a T^d h^k\Lambda(T)^k .
\end{equation*}

It remains to consider $h,T\ge1$ with $h\le T^4$ and $T\le h^2$,
since the part where both are at most one is bounded. On this set
$\Lambda(g)$ is bounded by a constant times each of $\Lambda(T)$
and $\Lambda(h)$. The factorization \eqref{factor} at $s=d$ becomes
\begin{equation*}
 (g\Lambda(g))^n\le C_a
 \big(T^d h^k\Lambda(T)^k\big)^{n/d}
 \big((h\Lambda(h))^{2n}\big)^{(n-k)/d}.
\end{equation*}
H\"older's inequality and \eqref{weightedSob} now give
\begin{equation*}
 Z^n\le C_a\big\{1+(1+Z)^{2n/3}+I+
                         I^{n/d}(1+Z)^{2n(n-k)/d}\big\}.
\end{equation*}
Since $n-2n(n-k)/d=nk/d$, Young's inequality yields
$Z\le C_a(1+I^{1/k})$. This completes the proof.
\end{proof}

\begin{rem}
Here is a simple illustration of the difference between the two
logarithmic conditions. On a flat torus choose a cutoff $0\le\rho\le1$
supported in a coordinate ball and equal to one on a smaller ball.
With $x=\operatorname{Re}z_1$, let
\begin{equation*}
 h_j=c_j\big(1-\rho+j^{-1}\rho(2+\sin jx)\big)
\end{equation*}
in the ball and $h_j=c_j$ elsewhere, with $\int_X h_j^n\,\dmu=1$.
The constants $c_j$ are bounded above and below by positive constants.
Thus $\|\nabla h_j\|_{L^\infty}$ stays bounded. On a set of uniformly
positive measure in the smaller ball where $|\cos jx|\ge1/2$,
$h_j$ is comparable to $1/j$ and $|\nabla\log h_j^n|$ to $j$.
For $f_j=h_j^n$ the integrals in \eqref{critweighted} therefore
tend to infinity, although \eqref{criticalgrad} gives a uniform
estimate for the solutions of \eqref{introMA}.
\end{rem}

\para{A weaker hypothesis on the density}
The preceding proof also allows us to replace \eqref{entropy} in
Theorems~\ref{thk} and \ref{general} by
\begin{equation*}
 \int_X h^n\log^n(e+h)\big(\log\log(e^e+h)\big)^r\,\dmu\le K_0,
 \qquad r>n-1 .
\end{equation*}
The powers of $D_p$ are unchanged, and the constants now depend
on $r$ in place of $q$. For the oscillation of the potential, Qiao
\cite[Theorems 1.3 and 1.5]{Q} obtained bounds with $r>n$ in the
settings considered there and gave examples of failure for
$r\le n-1$ in \cite[Example 7.7]{Q}. Here the background $\chi$
is fixed and satisfies \eqref{margin}.

\smallskip
It suffices to prove Corollary~\ref{small} under the weaker hypothesis.
In fact, in the proofs of Theorems~\ref{thk} and \ref{general} the only
other use of \eqref{entropy} is the bound for $\|h\|_{L^n}$, which ensures
that the measure of $\{f_0>0\}$ is small in Lemma~\ref{reduce}.
For $0\le b\le h$ use the decomposition $b=\sum_j b_j$ in the proof
of Theorem~\ref{critical}, with $a=r/n$. By \eqref{bands}, with
$C_a K_0$ on the right, the sum of the bounds in \eqref{logcost}
for $j\ge J$ is at most
\begin{equation*}
 C_r K_0^{1/n}
 \bigg(\sum_{j\ge J}(1+j)^{-r/(n-1)}\bigg)^{(n-1)/n}
 +C\sum_{j\ge J}2^j e^{-2^j}.
\end{equation*}
For $n=1$ the factor following $C_rK_0^{1/n}$ is $(1+J)^{-r}$.
Here we used $p=\infty$ and $m_j=\|b_j\|_{L^n}+e^{-2^j}$ as before.
This tends to zero uniformly as $J$ tends to infinity. Fix $J$
large. For each remaining nonzero $b_j$ take
$m_j=\|b_j\|_{L^n}\le C_J\mu\{b>0\}^{1/n}$. The bound
$C m_j\log(e+C_J/m_j)$ in \eqref{logcost} tends uniformly to zero
with $\mu\{b>0\}$.

\smallskip
For the comparison of potentials we need the determinant inequality
\eqref{auxdet} itself. Sum the functions $P_j$ and constants $\alpha_j$
of Lemma~\ref{aux} over the nonzero $b_j$ to obtain $P$ and $\alpha$.
By concavity and homogeneity of the determinant root,
\begin{equation*}
 c_0\det(\alpha I+\mathcal{D}P)^{1/n}
 \ge \sum_j c_0\det(\alpha_j I+\mathcal{D}P_j)^{1/n}>\sum_j b_j=b .
\end{equation*}
The case $b=0$ follows by taking $P=0$ and $\alpha>0$ arbitrarily
small. This proves the assertion.

\para{An example in a coordinate ball}
We conclude this section by showing that the bounds in
Theorems~\ref{thk} and~\ref{weightmeasure} can fail at $p=n$ and
$s=2n-k$, respectively.

\begin{prop}\label{counter}
On every compact K\"ahler manifold $(X,\omega)$ of dimension $n\ge2$
there are smooth functions $u_j$ with $\sup_Xu_j=0$ and $\omega+\ddbar u_j\ge\omega/2$
such that $\|u_j\|_{L^\infty}$ stays bounded and
$\|\nabla u_j\|_{L^\infty}\to\infty$. For each $2\le k\le n$ define
$h_j$ by \eqref{hessian} with $\chi=\omega$ and put $f_j=h_j^k$.
Then
\begin{equation}\label{failure}
 \sup_j\bigg\{\|h_j\|_{L^{2n}}+\|\nabla h_j\|_{L^n}+
 \int_X|\nabla\log f_j|^{2n-k} f_j\,\dmu\bigg\}<\infty .
\end{equation}
\end{prop}

\begin{proof}
Below the critical exponent one can use a radial power, as in
\cite[Example 3.1]{GPS}. At the critical exponent the difficulty
is that the tangential second derivatives of a radial function
contain its first derivative divided by the radius. We use a real linear
function times a slowly growing radial factor. Its gradient contains
the factor itself, while its second derivatives involve only
derivatives of the factor. A smaller radial term will ensure
positivity.

\smallskip
We shall construct a family $u_\eps$ satisfying slightly stronger
bounds. Write $h_\eps=F(A_{u_\eps})$,
$g_\eps=|\nabla h_\eps|$. For any fixed smooth positive homogeneous
operator of degree one on the positive cone we have
$\|h_\eps\|_{L^{2n}}\le C$ and
\begin{equation}\label{counterg}
 \sup_\eps\int_X g_\eps^n\log^{n-1}(e+g_\eps)
             \big(\log\log(e^e+g_\eps)\big)^{n-1}\,\dmu<\infty .
\end{equation}
For $F=F_k$ with $2\le k\le n$, write $f_\eps=h_\eps^k$ and
$T_\eps=|\nabla\log f_\eps|$. Then
\begin{equation}\label{counterweighted}
 \sup_\eps\int_X T_\eps^{2n-k}\log^{k-1}(e+T_\eps)
        \big(\log\log(e^e+T_\eps)\big)^{k-1} f_\eps\,\dmu<\infty .
\end{equation}

Fix a point of $X$ and a holomorphic coordinate ball about it.
Write $\omega_0=i\sum dz_i\wedge d\bar z_i$ in this ball and
take $\chi=\omega$. We use Euclidean derivatives in the following
local calculation. Put $r=|z|$,
$R=(r^2+\eps^2)^{1/2}$ and $t=\log(1/R)$. Choose a fixed large $t_0$ and
then the radius and $\eps$ small enough that $t\ge t_0$ throughout
the ball. Put $a(t)=\log\log\log t$ and set
\begin{equation*}
 b(t)=a'(t)=\frac{1}{t\log t\log\log t}.
\end{equation*}
For $x=\operatorname{Re} z_1$
and a large constant $A$ consider
\begin{equation}\label{model}
 U_\eps=xa(t)+A R b(t).
\end{equation}
For $1\le j\le3$, real differentiation gives
$|\nabla^jR|\le C_j R^{1-j}$, $|\nabla^jt|\le C_jR^{-j}$ and
$|b^{(j)}(t)|\le C_jb(t)t^{-j}$. Since $\nabla^2x=0$ and $|x|\le R$, every term in the second
and third derivatives of $xa(t)$ contains at least one derivative
of $a$. Thus
\begin{equation*}
 |\nabla^j(xa(t))|\le C b(t)R^{1-j},\qquad j=2,3 .
\end{equation*}
The complex Hessian of $R$ is
\begin{equation*}
 R_{i\bar j}=\frac{\delta_{ij}}{2R}-\frac{\bar z_i z_j}{4R^3}.
\end{equation*}
Its eigenvalues lie in $[1/(4R),1/(2R)]$. In addition to $b(t)R_{i\bar j}$,
the complex Hessian of $Rb(t)$ contains the terms
\begin{equation*}
 b'(t)(R_i t_{\bar j}+t_i R_{\bar j})+
 R b''(t)t_i t_{\bar j}+R b'(t)t_{i\bar j}.
\end{equation*}
Their norm is at most $C b(t)/(Rt)$. Thus for $t_0$ large,
$\ddbar(Rb(t))\ge b(t)\omega_0/(8R)$. We may now fix $A$ large
enough, independently of $\eps$, to obtain by equivalence of the
two metrics
\begin{equation}\label{pinch}
 c\,\frac{b(t)}R\,\omega\le\ddbar U_\eps\le C\,\frac{b(t)}R\,\omega .
\end{equation}
The third derivatives satisfy $|\nabla^3U_\eps|\le C b(t)/R^2$.

\smallskip
Choose a smooth cutoff supported in the ball and equal to one on a
smaller concentric ball. Multiply $U_\eps$ by this cutoff and by a
sufficiently small fixed positive constant, and subtract the supremum.
All derivatives up to order three of the cutoff potential are uniformly
bounded on the transition annulus before normalization,
so the resulting $u_\eps$ satisfy $\omega+\ddbar u_\eps\ge\omega/2$.
The oscillations are bounded because $Ra(t)$ is bounded. At the
origin the derivative in $x$ is a fixed positive multiple of
$a(\log(1/\eps))$, which tends to infinity.

\smallskip
On the inner ball the eigenvalues of $A_{u_\eps}$ are comparable
to $1+b(t)/R$. After division by this number the matrices range in
a compact subset of the positive cone. Differentiating the matrix
in a smooth unitary frame costs at most $Cb(t)/R^2$ from the third
derivatives and $C(1+b(t)/R)$ from the frame and the metric.
The latter is also bounded by $Cb(t)/R^2$ since $b(t)e^t\to\infty$.
By homogeneity of $F$ and degree-zero homogeneity of its derivative,
\begin{equation*}
 c(1+b(t)/R)\le h_\eps\le C(1+b(t)/R),\qquad
 g_\eps\le C b(t)/R^2 .
\end{equation*}
The density of $d\mu$ is bounded in these coordinates.
Use $r^{2n-1}\,dr=r^{2n-2}R\,dR\le R^{2n-1}\,dR$. The logarithms $\log(e+g_\eps)$ and
$\log\log(e^e+g_\eps)$ are bounded by $Ct$ and $C\log t$,
respectively. The contribution of the inner ball to
\eqref{counterg} is therefore bounded by a constant times
\begin{equation*}
 \int_{t_0}^\infty b(t)^n t^{n-1}(\log t)^{n-1}\,dt
 =\int_{t_0}^\infty\frac{dt}{t\log t\,(\log\log t)^n}<\infty .
\end{equation*}
Likewise the $2n$-th moment of $h_\eps$ is bounded by a constant
times $1+\int_{t_0}^\infty b(t)^{2n}\,dt$. Finally,
$T_\eps=k g_\eps/h_\eps\le C/R$. Since $b(t)e^t$ tends to infinity,
$T_\eps^{2n-k} f_\eps\le C b(t)^k R^{-2n}$ in the inner ball.
The same integral with $n$ replaced by $k$ proves
\eqref{counterweighted} for $k>1$. On the complement of the inner ball all integrands are uniformly
bounded, since the matrices are uniformly positive and all derivatives
of the potential up to order three are bounded there. Taking
$\eps_j\downarrow0$ and $u_j=u_{\eps_j}$ gives \eqref{failure}
for all $2\le k\le n$ with the same sequence.
\end{proof}

For $k=n$ we have $f_j\ge 2^{-n}$ and $\|f_j\|_{L^2}\le C$. Thus both
(4.16) and the first alternative in (4.17) of \cite{GPS} hold.
By \eqref{identity}, the integral in \eqref{introI} stays bounded
at $p=n$. This settles the endpoint question raised just before
Example 3.1 of \cite{GPS}.

\smallskip
The same construction works for any fixed admissible $\chi$ in
\eqref{PDE}. On the transition annulus choose the multiplying constant
small enough that $A_{u_\eps}-\delta I\in\Gamma$ there, by
\eqref{margin}. On the inner ball $A_{u_\eps}/(1+b(t)/R)$ lies in a
compact subset of $\Gamma$. Indeed it is a convex combination of
$A_0$ and a uniformly positive matrix with bounded eigenvalues by
\eqref{pinch}. Thus the estimates for $h_\eps$ and $g_\eps$ still hold.

\smallskip
Notice that $h_\eps(0)$ tends to infinity. Hence there is no
conflict, for $k=2$, with the bounded-density estimates of
\cite{JLZ}. The examples prove sharpness of the two integrability
exponents. For the logarithmic refinements there remains a gap
of one power of the first logarithm, both for $\nabla h$ in
\eqref{counterg} and for $\nabla\log f$ in \eqref{counterweighted}.

\section*{A remark on the Hermitian case}\label{hermitian}

Theorems~\ref{thk} through~\ref{critical} hold on compact Hermitian
manifolds as well. The local construction in Proposition~\ref{counter}
applies without change.
To avoid the normalization constant in the Hermitian Monge-Amp\`ere
equation \cite{TW}, one can construct the auxiliary potentials of
Lemma~\ref{aux} locally and add them after a convex truncation
\cite{GP,LiuH}.

\smallskip
For the heat regularization one uses the Bismut connection in
\eqref{commute} \cite{Ba,Tong} and the invariant measure given by
Gauduchon's theorem \cite{Ga}. In Lemma~\ref{product}, half the
sum of squares of the mixed derivatives in \eqref{LG} suffices to
absorb the Chern torsion terms up to $CG\T$, as in
\cite[(3.9), (3.10)]{GS}. See also \cite{Ha2,Z} for earlier
gradient estimates.

\end{document}